\documentclass[12pt]{amsart}
\usepackage{amssymb,amsfonts,amsmath,amsthm,cite,verbatim}
\usepackage{xcolor}
\usepackage{tikz}
\usepackage{graphicx}
\usepackage[left=2.5cm, right=2.5cm, top=3.5cm, bottom=3.5cm]{geometry}
\usepackage{graphicx}
\usepackage{hyperref}
\usepackage{mathdots}
\usepackage{diagbox}
\usepackage[normalem]{ulem}
\usepackage{array,tabularx}
\usepackage{array,tabularx} 
\usepackage{booktabs}
\usepackage{multirow}
\usepackage{float}
\usepackage{caption}
\usepackage{enumitem}
\newtheorem{theorem}{Theorem}[section]
\newtheorem{theo}[theorem]{Theorem}
\newtheorem{prop}[theorem]{Proposition}
\newtheorem{lem}[theorem]{Lemma}

\newtheorem{cor}[theorem]{Corollary}

\newcommand{\ZZ}{\mathbb{Z}}

\newcommand{\RR}{\mathbb{R}}

\def\x{\mathbf{x}}

\title{$h^*$-Polynomial of graphical Zonotope}

\author{Xinru Jiang}
\address{School of Mathematics and Statistics, Hainan University, Haikou 570228,
P.R. China}
\email{chiang\_11110@163.com}
\author{Yangbiao Zhou*}
\thanks{*Corresponding author}
\address{School of Mathematics and Statistics, Hainan University, Haikou 570228,
P.R. China}
\email{zhouyangbiao520@gmail.com}

\begin{document}

\begin{abstract}
We study the Ehrhart polynomial of graphical zonotopes of pseudograph, which are classical polytopes whose rich structures establish a connection between graph theory and polyhedral geometry. The $h^*$-polynomial is the numerator of the generating function associated with the Ehrhart polynomial. Stanley \cite{stanley1990} established a remarkable result concerning the Ehrhart polynomials of general zonotopes. In this paper, we provide a graph-theoretic description of the $h^*$-polynomial of graphical zonotopes and construct a triangulation of their structure. We show that this triangulation is regular and unimodular, and prove that graphical zonotopes possess the Integer Decomposition Property. Consequently, we obtain the unimodality of their $h^*$-polynomials. Moreover, we characterize the graphs for which the $h^*$-polynomial of the corresponding graphical zonotope is palindromic.
\end{abstract}

\maketitle

\vspace{-5mm}

\noindent
\begin{small}
 \emph{Mathematic subject classification:} 52B20,05A15,05C30,05C31,05E05,52B15
\end{small}

\noindent
\begin{small}
\end{small}

\section{introduction}\label{section1}
The enumeration of integer points in lattice polytope is a central problem in algebraic and enumerative combinatorics.\emph{The Ehrhart polynomial} of lattice $d$-polytope $\mathcal{P}$ encodes information about the number of integer lattice points in nonnegative integral dilates of $\mathcal{P}$. By Ehrhart's theorem \cite{ehrhart1962}, declared the Ehrhart polynomial of $\mathcal{P}\subset \RR^d$
\[
L_{\mathcal{P}}(t):=\#(t\mathcal{P}\cap \ZZ^d)
\]
is a polynomial in $t$ of degree $d$. And its generating function, called \emph{Ehrhart series}, has the rational form
\[
Ehr_{\mathcal{P}}(z):=1+\sum_{t\geq1}L_{\mathcal{P}}(t)z^t=\frac{h_{\mathcal{P}}^*(z)}{(1-z)^{d+1}}.
\]
We call $h_{\mathcal{P}}^*(z)$ the \emph{$h^*$-polynomial} of degree at most $d$ of $\mathcal{P}$ and \emph{$h^*$-vector} its coefficients vector. An important tool is the $h^*$-polynomial  of a integer convex polytope, which encodes its Ehrhart polynomial $L_{\mathcal{P}}(t)$ in the basis $\binom{t}{d},\binom{t+1}{d},\cdots,\binom{t+d}{d}$. Stanley \cite{stanley1980} has a classical assertion that the coefficient of $h^*$-polynomial are always nonnegative integers. This lays the foundation for in depth research into the inequalities among the coefficients of $h^*$-polynomials; this field remains an active area of research. That problem concerning palindromicity, unimodality, log-concavity and real-rootedness of $h^*$-polynomial, following the work include: inequalities and structural constraints developed by Stapledon \cite{stapledon2009}. Related developments address log-concavity and unimodality in algebra, combinatorics, and geometry \cite{stanley1989}, as well as degree-two lattice zonotopes \cite{beck2023}. Zhou \cite{zhou2026} conducted reseach on a class of alternating periodic polytope. Braun \cite{braun2016} provides a broader survey of unimodality problems in Ehrhart theory. More recent work has also explored equivariant aspects of Ehrhart theory \cite{elia2024}.

A fundamental class of polytopes are zonotope, which make an appearance in various areas of mathematics. We begin by defining the \textbf{Minkowski sum} of the polytopes $\mathcal{P}_1,\mathcal{P}_2,\cdots,\mathcal{P}_n\subset \RR^d$ as
\[
\mathcal{P}_1+\mathcal{P}_2+\cdots+\mathcal{P}_n=\left\{\mathbf{x_1}+\mathbf{x_2}
+\cdots+\mathbf{x_n}:\mathbf{x_j}\in \mathcal{P}_j\right\}.
\]

A \textbf{zonotope} is defined as the Minkowski sum of finitely many line segments. By definition, every zonotope can be reprensented as

Given $n$ vectors $\mathbf{v_1,v_2,\cdots,v_n}\in \RR^d$, then by definition,the Minkowski sum of these $n$ segments is
\[
\mathcal{Z}(\mathbf{X})=\left\{\sum_{i=1}^n\lambda_i\mathbf{v_i}: 0\leq \lambda_i\leq1\right\}.
\]
where $X=\{\mathbf{v}_1,\mathbf{v}_2,\cdots,\mathbf{v}_n\}$ is a finite list of vectors in $\RR^d$. And if all vectors in $\mathbf{X}$ are integral, then $\mathcal{Z}(\mathbf{X})$ is a lattice zonotope. Up to translation,  zonotope generated by this vectors. Shephard \cite{shephard1974} studied the combinatorial properties of zonotopes, while Stanley \cite{stanley1990} gives a graceful formula for the Ehrhart polytope of a lattice zonotope(i.e. $\mathbf{v_1,v_2,\cdots,v_n}\in \ZZ^d$).
\begin{theo}[Stanley\cite{stanley1990}]\label{Thstanley}
Let the zonotope $\mathcal{Z}$ is generated by integer vector $\mathbf{v_1,v_2,\cdots,v_n}\in \ZZ^d$.Then
\[
L_{\mathcal{Z}}(t)=\sum_{I}g(I)t^{|I|}
\]
where $I$ ranges over all linearly independence subsets of $\{\mathbf{v_1,v_2,\cdots,v_n}\}$,and $g(I)$ denotes the greatest common divisor of all minors of size $|I|$ of the matrix with vectors indexed by elements of $I$ as columns,where $g(\emptyset):=1$.
\end{theo}
For other study angles: Beck \cite{beck2019} gave a combinatorial description of $h^*$-polynomial of zonotope and proved that these polynomials have only real roots. Consequently, their coefficient sequences are log-concave and unimodal; and Richter \cite{richter1994} established fundamental connections between zonotopes and oriented matroids by zonotopal tilings and the Bohne--Dress theorem. 

Let $G$ be a finite undirected pseudograph with node set $[d]:=\{1,2,\cdots,d\}$, with \emph{loops, multiple edges and isolated vertices} allowed, we define the \textbf{graphical zonotope} in $G$, denoted by $\mathcal{Z}_G$, as the Minkowski sum of the line segment $[\mathbf{e_i,e_k}]$ for all edges $jk$ of $G$, where $\mathbf{e_j}$ is the $j$-th unit vector. Namely
\[
\mathcal{Z}_G=\sum_{jk\in E(G)}[\mathbf{e_j,e_k}]
\]
where $E(G)$ as the edge set of $G$ and $\mathcal{Z}_G=\{\mathbf{0}\}$ if $E(G)=\emptyset$. Each loop at a vertex $j$ contributes the singleton $\{e_j\}$ to the Minkowski sum and hence induces an integral translation. In particular, deleting loops preserves both the Ehrhart polynomial and the $h^*$-polynomial. A family of $m$ parallel edges $(j,k)$ contributes the dilated segment $m[\mathbf{e}_j,\mathbf{e}_k]$. To simplify the notation, we set 
\[
L_G(t):=L_{\mathcal{Z}_G}(t), \quad h_G^*(z):=h_{\mathcal{Z}_G}^*(z)\quad and\quad Ehr_G(z):=Ehr_{\mathcal{Z}_G}(z).
\]
When $G$ is completed graph $K_d$, the graphical zonotope is the \textbf{permutahedron}
\[
\mathcal{P}_d=conv\{(\pi(1)-1,\pi(2)-1,\cdots,\pi(d)-1): \pi \in S_d\},
\]
that is, the convex hull of $(0,1,\cdots,d-1)$ and all points formed by permuting its entry. For the reseach of graphcial zonotope, Padrol, Pilaud, and Poullot \cite{padrol2022,padrol2025} investigated deformation cones of hypergraphic polytopes and deformed graphical zonotopes; and in \cite{postnikov2009},Alexander.P conduct systematic study centered on permutohedron and gives the coefficient formula of the Ehrhart polynomial of $\mathcal{P}_d$. We say the permutahedron $\mathcal{P}_d$ is the Minkowski sum of the line segments between each of unit vector in $\RR^d$. It is not hard to show that exist a \textbf{hyperplane} $H=\{\x \in \RR^d:\sum_{i=1}^dx_i=d(d-1)/2\}$ over the permutahedron and then $\mathcal{P}_d$ is $(d-1)$-dimensional and has $d!$ vertices. Thus we can conclude all simple-graphical zonotope are not exceeding $(d-1)$-dimensional. In fact, its dimension equals $d-c(G)$, where $c(G)$ denote the connected components of $G$.

Our first main result illustrates a closed expression of Ehrhart series of graphical zonotope by graph satistics and Eulerian polynomial.
\begin{theo}\label{EhrGz}
The Ehrhart polynomial of graphical zonotope $\mathcal{Z}_G$ is 
\[
L_G(t)=c_rt^r++\cdots+c_1t+c_0
\]
and consequently the $h^*$-polynomial of graphcial zonotope $\mathcal{Z}_G$ can be written
\[
h_G^*(z)=(1-z)^r+z\sum_{k=1}^rc_kA_k(z)(1-z)^{r-k},
\]
where $r=d-c(G)$ is the dimension of $\mathcal{Z}_G$ and $c_k$ equals the number of forest subgraph on $d$ nodes with $k$ edges, $A_k(z)$ is the $k$-the Eulerian polynomial.
\end{theo}
Our second main theorem is the following, gives the algebraic property of the $h^*$-polynomial of graphical zonotope.
\begin{theo}\label{hGz}
Let $\mathcal{Z}_G$ be a graphical zonotope of simple graph $G$, then the zonotope $\mathcal{Z}_G$ has the Integer Decomposition Property and the $h^*$-polynomial
\[
h_G^*(z)=h_0^*+h_1^*z+\cdots+h_r^*z^{r}
\]
is unimodal. In particular, if $G$ is bridgeless, then the coefficient of $h_G^*(z)$ satisfies
\[
h_0^*+h_1^*+\cdots+h_{j+1}^*\geq h_{r}^*+\cdots+h_{r-j}^*\quad  \text{for}\quad 0\leq j\leq \left[\frac{r}{2}\right]-1
\]
and
\[
h_0^*+h_1^*+\cdots+h_j^*\leq h_{r}^*+\cdots+h_{r-j}^*\quad  \text{for}\quad 0\leq j\leq r.
\]
\end{theo}

Hibi \cite{hibi1992} provided a criteria that $h^*$-polynomial of polytope $\mathcal{P}$ is symmtric if and only if $\mathcal{P}$ is \textbf{Gorenstein polytope}. Although the $h^*$-polynomial of every graphical zonotope is unimodal, palindromicity depends more sensitively on the structure of the underlying graph. For instance, $h_{C_3}^*(z)=1+4z+z^2$, whereas $h_{K_4}^*(z)=1+34z+55z^2+6z^3$. Both simple graphs are connected, yet only the former has a palindromic $h^*$-polynomial. This observation motivates the following question. To address which graphs give rise to graphical zonotopes with palindromic $h^*$-polynomials, we recall two graph-theoretic notions. A \textbf{bond} of a graph is an inclusion-minimal nonempty \emph{edge cut}. A \textbf{block} is a maximal connected subgraph having no cut vertex. Under this convention, bridges form single-edge blocks, and isolated vertices form trivial blocks. Our main result characterizes palindromicity in terms of the bonds and blocks of the underlying graph.
\begin{theo}\label{h*z}
Let $G=(V,E)$ be a finite pseudograph and $\mathcal{Z}_G$ be its graphical zonotope. Then the following conditions are equivalent:
\begin{enumerate}
\item[(I)] The $h^*$-polynomial of $\mathcal{Z}_G$ is palindromic;
\item[(II)] All bonds of $G$ have the same size, either 1 or 2;
\item[(III)] Either $G$ with deleting loops is a forest or every block of $G$ containing at least one edge is a cycle.
\end{enumerate}
\end{theo}
\subsection{Structure} The remainder of this paper is organized as follows. In Section \ref{section2}, we investigate the Ehrhart polynomials and Ehrhart series of graphical zonotopes and establish deletion–contraction recurrences. Section \ref{section3} studies their triangulations, the integer decomposition property, and inequalities for the coefficients of their $h^*$-polynomials. We also establish the characterization of palindromicity in Theorem \ref{h*z}. In Section \ref{section4}, we examine several families of graphs and discuss directions for further research.

\section{Ehrhart polynomial and Ehrhart series of graphical zonotope}\label{section2}
\subsection{Half-Open Decompositions and Forest Enumberation}
According to the above statement, up to translation, every zonotope can be generated by certain vectors.The segement $[\mathbf{e}_j,\mathbf{e}_k](1\leq j<k\leq d)$ can be written
\begin{equation}\label{seg}
[\mathbf{e}_j,\mathbf{e}_k]=\{\lambda \mathbf{e}_j+(1-\lambda)\mathbf{e}_k: 0\leq \lambda \leq1\}=\{\mathbf{e}_k+\lambda(\mathbf{e}_j-\mathbf{e}_k): 0\leq \lambda \leq1\},
\end{equation}
thus the segment $[\mathbf{e}_j,\mathbf{e}_k]$ can be regarded as obtained by translating the segment $[0,\mathbf{e}_j-\mathbf{e}_k]$. By the definition of Minkowski sum, the sum has additivity. Namely, if $G=H \cup K$ as a disjoint union, then
\[
\mathcal{Z}_G=\mathcal{Z}_{H\cup K}=\mathcal{Z}_H+\mathcal{Z}_K.
\]
Therefore by \ref{seg}, the graphical zonotope $\mathcal{Z}_G$ cna be obtained by translating $\mathcal{Z}(X_G)$ with intergal point, where $X_G=(u_e)$ is a list of vectors and $u_e=\mathbf{e}_j-\mathbf{e}_k$ for $e=(j,k)\in E(G)$. And the counts of lattice points of $\mathcal{Z}_G$ unchanged. Next we will show that the graphical zonotope can be neatly decomposed into a disjoint union of half-open parallelepipeds. Suppose that $W=(\mathbf{w_1,w_2,\cdots,w_m})\in \RR^d$ are linearly independent list of vectors, and let $\sigma=(\sigma_1,\sigma_2,\cdots,\sigma_m) \in \{-1,1\}^m$, we define
\[
\Pi^{\sigma}(W):=\left\{\sum_{i=1}^m\lambda_i\mathbf{w_i}:\begin{array}{l} 
0 \le \lambda_j < 1 \text{ if } \sigma_j = -1 \\ 
0 < \lambda_j \le 1 \text{ if } \sigma_j = 1 
\end{array}\right\},
\]
that say, $\Pi^{\sigma}(W)$ is a half-open parallelepiped generated by $\mathbf{w_1,w_2,\cdots,w_m}$, and the signs $\sigma$ keep track of those facets of the parallelepiped that are included and excluded from the closure of the parallelepiped. We adopt that convention that $\Pi(\emptyset)=\{\mathbf{0}\}$.

The following lemma gives every zonotope can be decomposed into the disjoint union of translates of parallelepiped defined above.
\begin{lem}[\cite{beck2020},\textbf{Lemma 9.1}]\label{dep}
The zonotope $\mathcal{Z}(\mathbf{u_1,u_2,\cdots,u_n})$ can be written as a disjoint union of translates of  $\Pi^{\sigma}(W)$, where $W=\{\mathbf{w_1,w_2,\cdots,w_m}\}$ ranges over all linearly independent subsets of $\mathbf{u_1,u_2,\cdots,u_n}$, each equipped with an appropriate choice of signs $\sigma=\{\sigma_1,\sigma_2,\cdots,\sigma_m\}$.
\end{lem}

Let $X=(v_1,\ldots,v_n)$ be a finite list of vectors in $\RR^d$, and let $\mathcal I(X)$ denote the collection of linearly independent sublists of $X$. Then by lemma \ref{dep} there exist translation vectors $\bar{f}_I$ and sign vectors $\sigma_I$ such that
\[
\mathcal Z(X)
=\bigsqcup_{I\in\mathcal I(X)}
\bigl(\bar{f}_I+\Pi^{\sigma_I}(X_I)\bigr),
\]
where $X_I=(v_i)_{i\in I}$. We provide an assertion for determining the linear independence of the vectors corresponding to the edges in $G$.

\begin{lem}\label{cir}
Suppose $G=(V,E)$ as pseudograph,  a subset of $\{\mathbf{e}_j-\mathbf{e}_k: jk\in E(G)\}$ is linearly independent if and only if the corresponding edge set is acyclic. In particular, the set $\{\mathbf{e}_j-\mathbf{e}_k: jk\in E(G)\}$ is linearly independent if and only if $G$ is a forest.
\end{lem}
\begin{proof}
Without loss of generality assume $G$ is connected.We firstly prove the  necessity, if the vectors are linearly independent, then subgraph $G$ on contain cycle. Suppose, to the contrary, that $G$ contain
a circle $C$ consist of $i_1,i_2,\cdots,i_k(k\leq d)$. By choosing signs according to the orientations of the edges, we obtain
\[
(\mathbf{e}_{i_1}-\mathbf{e}_{i_2})+(\mathbf{e}_{i_2}-\mathbf{e}_{i_3})
+\cdots+(\mathbf{e}_{i_{k-1}}-\mathbf{e}_{i_{k}})+(\mathbf{e}_{i_k}-\mathbf{e}_{i_1})=0
\]
This is a nontrivial linear relation among th edge vectors corresponding to the cycle.Hence these vectors, and therefore the entire family, are linearly dependent.This contradicts the assumed linear independence. Thus $G$ contains no cycle.

Next to prove the vectors are linearlr independent if $G$ no contain cycle.Suppose $G$ acyclicly connected graph, then $G$ is tree. Let us assumming there exist a linear relation
\begin{equation}\label{linear}
\sum_{e\in E(\bar{G})}t_{e}u_e=0 ,\quad t_{e}\in \RR. 
\end{equation}
where $u_e=\mathbf{e}_j-\mathbf{e}_k$. Since every finite tree with at least two vertices has at least one leaf. By \ref{linear}, some elements can be partially cancel out and remaining $\mathbf{e}_v$ corresponding to the leaf $v$. Thus gives
\[
\sum_{\text{v is leaf of G}}t_v\mathbf{e}_v=0.\]
But $\mathbf{e}_j$ and $\mathbf{e}_k$ are linearly independent for $j\ne k$, then the coefficient $t_v=0$. Removing $e$ and repeating this argument shows that all coefficient of \ref{linear} vanish. Then their are linearly independent. This proves the assertion.
\end{proof}

\begin{cor}\label{zdep}
Let $G=(V,E)$ be a finite undirected graph, and let 
\[
\mathcal{F}(G):=\{F\subseteq E : (V,F) \text{is a forest}\}.
\]
Then the graphical zonotope $\mathcal{Z}_G$ admits a disjoint decomposition
\[
\mathcal{Z}_G=\bigsqcup_{F\in \mathcal{F}(G)}(\bar{f}_F+\Pi^{\sigma}(X_F)),
\]
where $X_F=(u_e)_{e\in F}$ is linearly independent list of corresponding to $F$ and $\bar{f}_F$ is a translation vector.
\end{cor}
\begin{proof}
As we mentioned above, any graphical zonotope $\mathcal{Z}_G$ is an integral translate of the zonotope $\mathcal{Z}(X_G)$. Applying lemma \ref{dep}, $\mathcal{Z}(X_G)$ can be decomposed into some translates of half-open parallelepiped as follows
\[
\mathcal{Z}(X_G)=\bar{f}+\bigcup \Pi^{\sigma}(W),
\]
where $\bar{f}$ is  translates and $\mathbf{w_1,w_2,\cdots,w_m}$ ranges over all linearly independent subsets of $X_G$. Thus existing total translates $\bar{f}_F$ such that $\mathcal{Z}_G$ can be obtained by translating $\Pi^{\sigma}(W)$. By lemma \ref{cir}, the graph with edges corresponding to a linearly independent subset of its contains no cycle, then $\mathcal{Z}_G$ can be decomposed based on forest subgraph of $G$. This proves the assertion.
\end{proof}
\noindent \textbf{Remark.} \emph{The decomposition in Corollary \ref{zdep} includes parallelepipeds of dimensions ranging from $0$ to $r$. In particular, its $r$-dimensional pieces correspond to maximal spanning forests of $G$.}

\begin{lem}\label{para}
Suppose $\mathbf{w_1,w_2,\cdots,w_d}\in \ZZ^d$ are linearly independent, and let
\[
\Pi:=\{\lambda_1\mathbf{w}_1+\lambda_2\mathbf{w}_2+
\cdots+\lambda_d\mathbf{w}_d:0\leq \lambda_j<1,j=1,\cdots,d\}.
\]
Then
\[
\#(\Pi \cap \ZZ^d)=vol(\Pi)=|\det(\mathbf{w_1,w_2,\cdots,w_d})|
\]
and for any positive integer $t$,$\#(t\Pi \cap \ZZ^d)=vol(\Pi)t^d$.
\end{lem}
\begin{proof}
Because $\Pi$ is half open, we  can tile the $t$-th dilate $t\Pi$ by $t^d$ translates of $\Pi$, and hence
\[
L_{\Pi}(t)=\#(t\Pi \cap \ZZ^d)=\#(\Pi \cap \ZZ^d)t^d.
\]
And for integer polytope, the leading coefficient of the Ehrhart polynomial equals the volumns $vol(\Pi)=|\det(\mathbf{w}_1,\mathbf{w}_2),\cdots,\mathbf{w}_d)|$.Since we have equality of these polynomials for all positive integers $t$,
\[
\#(\Pi \cap \ZZ^d)=vol(\Pi).
\]
\end{proof}

\begin{cor}\label{LZt}
Decompose the zonotope $\mathcal{Z}\subset \RR^d$ into half-open parallelepipeds like to lemma \ref{dep}, Then the coefficient $c_k$ of the Ehrhart polynomial
\[
L_{\mathcal{Z}}(t)=c_rt^r+c_{r-1}t^{r-1}+\cdots+c_1t+c_0
\]
equals the sum of the volumns of the $k$-dimensional parallelepipeds in the decomposition of $\mathcal{Z}$.
\end{cor}
\begin{proof}
By the definition of zonotope and lemma \ref{dep}, let us assuming
\begin{equation}
\mathcal{Z}(X)=\bigcup_{S \subseteq X} \Pi_S^{\sigma},\label{bigcup}
\end{equation}
where $S$ is liearly independent subset of $X$, and $\Pi_S^{\sigma}$ is half-open parallelepied following lemma\ref{dep}. Lemma\ref{para} gives
\[
L_{\Pi}(t)=vol(\Pi)t^{\dim \Pi},
\]
By \ref{bigcup}
\[
L_{\mathcal{Z}(X)}(t)=\#(t\mathcal{Z}(X)\cap \ZZ^d)=\sum_{S\subseteq X}\#(t\Pi_S^{\sigma}\cap \ZZ^d)=\sum_{S\subseteq X}vol(\Pi_S^{\sigma})t^{\dim \Pi_S^{\sigma}}.
\]
Comparing the coefficient of the Ehrhart polynomial proving this corollary.
\end{proof}

\begin{lem}\label{union}
Suppose graph $G$ satusfying $G=H \cup K$ is a disjiont union, then for $t\geq 0$,\[L_G(t)=L_H(t)L_K(t).\]
\end{lem}
\begin{proof}
Since $G=H\cup K$ as a disjoint union, $E(G)=E(H)\cup E(K)$ is a disjoint union, and the Minkowski sum
\[
\mathcal{Z}_G=\sum_{jk \in E(G)}[\mathbf{e}_j,\mathbf{e}_k]=\sum_{jk \in E(H)}[\mathbf{e}_j,\mathbf{e}_k]+\sum_{jk \in E(K)}[\mathbf{e}_j,\mathbf{e}_k]=\mathcal{Z}_H+\mathcal{Z}_K.
\]
It is equivalent to the \textbf{cartesian product}
\begin{equation}\label{cart}
\mathcal{Z}_G=\mathcal{Z}_H\times \mathcal{Z}_K,
\end{equation}
and the intersection of the $t$-th dilates of $\mathcal{Z}_G$ and $\ZZ^r$
\[
t\mathcal{Z}_G \cap \ZZ^r=(t\mathcal{Z}_H\times t\mathcal{Z}_K)\cap \ZZ^r=(t\mathcal{Z}_H\cap \ZZ^{r_1}) \times (t\mathcal{Z}_K\cap \ZZ^{r_2})
\]
where $\dim(\mathcal{Z}_i)=r_i$ and $r=r_1+r_2$ and has proved this assertion.
\end{proof}
This lemma \ref{union} can be extended to any number of blocks of $G$.

\begin{lem}\label{vol}
Let $G$ be a finite connected pseudograph, the volumn of $\mathcal{Z}_G$ equals the number of spanning trees of $G$. In particular, if $G$ is unconnected, the volumn of $\mathcal{Z}_G$ equals the product of the numbers of spanning trees in each connected component of $G$.
\end{lem}
\begin{proof}
For this connected graph $G$ with node set $d$, $\deg(L_{_G}(t))\leq d-1$, since $G\subseteq K_d$ and $\dim(\mathcal{P}_d)=d-1$. Then the volumn of $\mathcal{Z}_G$ equals the leading coefficient of $L_{_G}(t)$(i.e.$c_{d-1}$). By corollary \ref{LZt}, $c_{d-1}$ equals the sum of the volumns of the $(d-1)$-dimensional parallelepiped in the decomposition of $\mathcal{Z}_G$. And by corollary \ref{zdep}, all $(d-1)$-dimensional parallelepiped as follows
\[
\Pi^{\sigma}(W)=\left\{\lambda_1\mathbf{w_1}+\lambda_2\mathbf{w_2}
+\cdots+\lambda_{d-1}\mathbf{w_{d-1}}:\begin{array}{l} 
0 \le \lambda_j < 1 \text{ if } \sigma_j = -1 \\ 
0 < \lambda_j \le 1 \text{ if } \sigma_j = 1 
\end{array}\right\},
\]
where $W={\mathbf{w}_1,\mathbf{w}_2,\cdots,\mathbf{w}_{d-1}}$ ranges over the sets of incident vectors dorresponding to all forest subgraph with edge set $\mathbf{S}$. Lemma \ref{LZt} gives
\begin{equation}\label{cd-1}
c_{d-1}=\sum_{\substack{\mathbf{S}\subseteq E(G)\\ |\mathbf{S}|=d-1}}vol(\Pi_{\mathbf{w}}^{\sigma}),
\end{equation}
since translation at lattice point unchanged volumn. While the parallelepiped is isomorphic to $(d-1)$-cube, then
\[
vol(\Pi_{\mathbf{w}}^{\sigma})=vol([0,1]^{d-1})=1.
\]
Thus we have $c_{d-1}$ is the number of spanning trees of $G$ by \ref{cd-1}, since any tree with node set $d$ only $d-1$ edges. And for unconnected case, the leading coefficient of $L_G(t)$ equal to the product of the leading coefficient of each connected component. Then by \ref{union} can prove this special case. 
\end{proof}

\begin{proof}[Proof of theorem \ref{EhrGz}]
The Ehrhart polynomial of $\mathcal{Z}_G$ can be written
\begin{equation}\label{LZGt}
L_G(t)=c_{r}t^{r}+\cdots+c_1t+c_0,
\end{equation}
since $\dim (\mathcal{Z}_G)=r\leq d-1$. And by corollary \ref{LZt}, the coefficient $c_k$ equal to the sum of the volumns of the $k$-dimensional parallelepiped in the decompsitiom of $\mathcal{Z}_G$ as lemma \ref{zdep}. Thus we have
\[
c_k=\sum_{\dim(\Pi)=k}vol(\Pi)=\# \{\Pi :\dim(\Pi)=k\},
\]
Combinating lemma \ref{cir} with \ref{zdep} , the number of $k$-dimensional parallelepiped equals the number of forest subgraph of $G$. Then,
\begin{equation}\label{ck}
c_k=\#\{F:\text{$F$ is forest subgraph of $G$ and $|E(F)|=k$}\}
\end{equation}
The Ehrhart series of $\mathcal{Z}_G$ is
\[
Ehr_G(z)=\sum_{t\geq0}L_G(t)z^t=\sum_{t\geq0}(\sum_{k=0}^{r}c_kt^k)z^t
\]
since $c_0=1$. By the identity $\sum_{t\geq0}t^kz^t=\frac{zA_k(z)}{(1-z)^{k+1}}$ for $k\geq1$. Multiplying both sides by $(1-z)^{r+1}$ yields
\[
h_G^*(z)=(1-z)^r+z\sum_{k=1}^rc_kA_k(z)(1-z)^{r-k},
\]
thus completelly vertifying theorem \ref{EhrGz}
\end{proof}

\subsection{Tutte polynomial and Deletion-Contraction Recurrences}

The \emph{Tutte polynomial} \cite{tutte1954} is an important two-varible polynomial associated with a finite graph.It encodes various combinatorial properties of the graph, including the numbers of spanning tress, forest and connected spanning subgraph. Let $X$ be a finite list of integer vectors in $\ZZ^d$. For each sublist $A \subseteq X$, let $r(A)$ denote the dimension of its real linear span. We defined the Tutte polynomial of vector set $X$ following in \cite{moci2012} is
\[
T_{X}(x,y)=\sum_{A\subseteq X}(x-1)^{r(X)-r(A)}(y-1)^{|A|-r(A)}
\]
Each sublist is indexed by a subset of the positions in \(X\), so that repeated vectors are distinguished.

Following \cite{moci2012}, for every $A\subseteq X$, we denote by $\langle A\rangle_{\ZZ}$ and $\langle A\rangle_{\RR}$ respectively the sublattice of $\varLambda=\ZZ^d$ and the sublattice of $U=\ZZ^d \otimes \RR$ spanned by $A$. And define
\[
\varLambda_A=\varLambda \cap \langle A\rangle_{\RR},
\]
the largest sublattice of $\varLambda$ in which $\langle A\rangle_{\RR}$ has finite index. We define $m$ as this index:
\[
m(A)=[\varLambda_A:\langle A\rangle_{\ZZ}].
\]
Notice that $m(tA)=t^{r(A)}m(A)$ and for every $A\subseteq X$ of maximal rank, $m(A)$ is equal to the great common divisor of the determinants of the bases extractd from $A$. We give the definition of \emph{arithmetic Tutte polynomial} of $X$ as
\[
M_X(x,y)=\sum_{A\subseteq X}m(A)(x-1)^{r(X)-r(A)}(y-1)^{|A|-r(A)}.
\]
There are many elegent results concerning this polynomial in \cite{moci2012}, such as $M_X(1,1)$ equals the volumn of the zonotope $\mathcal{Z}(X)$.Remark that $X$ is \emph{unimodular} if every basis extracted from $X$ spans $\varLambda$ over $\ZZ$, then $m(A)=1$ and $M_X(x,y)=T_x(x,y)$.

\begin{lem}[\cite{moci2012},\textbf{Proposition 4.5)}]\label{prop}
The number $\#(\mathcal{Z}(X)\cap \ZZ^d)$ of integer points in the zonotope is equal to $M_X(2,1)$.
\end{lem}

Thus we can construct the identity between the Ehrhart polynomial with arithmetic Tutte polynomial.

\begin{cor}\label{LZtMX}
For a list $X\subseteq \ZZ^d$, $L_{\mathcal{Z}(X)}(t)=t^{r(X)}M_X(1+\frac{1}{t},1)$.
\end{cor}
\begin{proof}
By lemma \ref{prop}, $\#(\mathcal{Z}(X)\cap \ZZ^d)=M_X(2,1)$, and $\mathcal{Z}(X)$ is essentially the Minkowski sum, hence $\mathcal{Z}(tX)=t\mathcal{Z}(X)$.
\begin{equation}\label{LZXt}
L_{\mathcal{Z}(X)}(t)=\#(t\mathcal{Z}(X)\cap \ZZ^d)=\#(\mathcal{Z}(tX)\cap \ZZ^d)=M_{tX}(2,1)
\end{equation}
While
\begin{align}
M_{tX}(x,y)&=\sum_{A\subseteq tX}m(A)(x-1)^{r(tX)-r(A)}(y-1)^{|A|-r(A)}\notag \\
&=\sum_{A\subseteq X}t^{r(A)}m(A)(x-1)^{r(X)-r(A)}(y-1)^{|A|-r(A)}\notag \\
&=t^{r(X)}M_X(1+\frac{x-1}{t},y).\label{MXxy}
\end{align}
Combinating \ref{LZXt} with \ref{MXxy},gives
\[
L_{\mathcal{Z}(X)}(t)=M_{tX}(2,1)=t^{r(X)}M_X(\frac{t+1}{t},1).
\]
\end{proof}

For a finite graph $G$, following \cite{moci2012}, the Tutte polynomial and arithmetic Tutte polynomial can be written
\begin{gather*}
T_G(x,y)=\sum_{A\subseteq E(G)}(x-1)^{c(A)-c(G)}(y-1)^{|A|+c(A)-|V(G)|}\\
M_G(x,y)=\sum_{A\subseteq E(G)}m(A)(x-1)^{c(A)-c(G)}(y-1)^{|A|+c(A)-|V(G)|}.
\end{gather*}
where $r(X)=|V(G)|-c(G)$ and $r(A)=|V(G)|-c(A)$ in graph $G$, which $c(G)$ denote the number of connected components of $G$ and $c(A)$ denote the number of connected components of $A$. And we can find that $G$ and the list $\{\mathbf{e}_k-\mathbf{e}_j: jk\in E(G)\}$ define the same matroid and have the same Tutte polynomial.
\begin{prop}
Let $X_G$ be a list of incident vectors of $G$. Then $m(A)=1$ for every sublist $A\subseteq X_G$ and
\begin{equation}\label{LGt}
L_G(t)=t^rT_G(1+\frac{1}{t},1).
\end{equation}
\end{prop}
\begin{proof}
Let $A\subseteq X_G$, and choose a maximal linearly independent sublist $B\subseteq A$. By Lemma \ref{zdep}, $B$ corresponds to a forest and forms a lattice basis of $\operatorname{span}_{\mathbb R}(B) \cap \mathbb Z^d$. Since $B$ is a basis of the real linear span of $A$, we have $\operatorname{span}_{\mathbb R}(B)=\operatorname{span}_{\mathbb R}(A)$. Thus
\[
\Lambda_A=\operatorname{span}_{\mathbb Z}(B)\subseteq\operatorname{span}_{\mathbb Z}(A)\subseteq\Lambda_A.
\]
It follows that $\operatorname{span}_{\mathbb Z}(A)=\Lambda_A$, and hence \(m(A)=1\). Consequently, we have $M_G(x,y)=T_G(x,y)$ since the vector matroid represented by $X_G$ is the graphic matroid of $G$. Then by corollary \ref{LZtMX},
\[
L_G(t)=t^{|V(G)|-c(G)}M_G(1+\frac{1}{t},1)=t^rM_G(1+\frac{1}{t},1)=t^rT_G(1+\frac{1}{t},1).
\]
\end{proof}

We need to perform some operations on the graph $G$, we define $G\setminus e$ denotes $G$ deleted the edge $e$ and $G/ e$ denotes $G$ contracting the vertices of non-loop $e$ for $e\in E(G)$. An edge $e$ is called a bridge if $c(G\setminus e)>c(G)$.
\begin{lem}
For any finite unoriented graph $G$, its Tutte polynomial existing the follows recurrence
\[
T_G(x,y)=\begin{cases}
T_{G\setminus e}(x,y)+T_{G/ e}(x,y),\quad &\text{if}\quad \text{e neither bridge nor loop},\\
xT_{G/ \{e\}}(x,y),\quad &\text{if}\quad \text{e is bridge},\\
yT_{G\setminus e}(x,y),\quad &\text{if}\quad \text{e is loop}.
\end{cases}
\]
and the initial condition $T_G(x,y)=1$ if $E(G)=\emptyset$.
\end{lem}
\begin{proof}
Suppose $G=(V,E)$ as a finite graph, decompose the Tutte polynomial of $G$ into two-part for $e\in E$
\begin{equation}\label{TGxy}
T_G(x,y)=T_1+T_2,
\end{equation}
where
\begin{gather*}
T_1=\sum_{A\subseteq E \setminus \{e\}}(x-1)^{c(A)-c(G)}(y-1)^{|A|+c(A)-|V|},\\
T_2=\sum_{B\subseteq E \setminus \{e\}}(x-1)^{c(B\cup \{e\})-c(G)}(y-1)^{|B\cup \{e\}|+c(B\cup \{e\})-|V|}.
\end{gather*}
The connected components of $G$ will add 1 by deleting the bridge $e$. If an edge $e$ neither bridge nor loop, for the first part, $c(A)$ and $c(G)$ remain unchanged,
\[
T_1=\sum_{A\subseteq E\setminus \{e\}}(x-1)^{c(A)-c(G)}(y-1)^{|A|+c(A)-|V|}=T_{G\setminus e}(x,y).
\]
For the second part, contracting an edge $e\in E$ cause $|V|$ minus 1 but conneted components unchange, then
\[
T_2=\sum_{B\subseteq E/\{e\}}(x-1)^{c(B)-c(G/ e)}(y-1)^{|B|+c(B)-|V(G/ e)|}=T_{G/ e}(x,y).
\]
Subsitute to \ref{TGxy},
\begin{equation}\label{Tgxy}
T_G(x,y)=T_{G\setminus e}(x,y)+T_{G/ e}(x,y).
\end{equation}
If $e$ as the bridge of $G$, $c(B\cup \{e\})=c(B)-1$, for the bridge-containing part,
\begin{align*}
T_2&=\sum_{B\subseteq E\setminus \{e\}}(x-1)^{c(B\cup\{e\})-c(G)}(y-1)^{|B\cup\{e\}|+c(B\cup\{e\})-|V|}\\
&=\sum_{B\subseteq E\setminus \{e\}}(x-1)^{c(B)-1-c(G)}(y-1)^{|B|+c(B)-|V|}=T_{G/ e}(x,y).
\end{align*}
Substitue to \ref{TGxy} give
\begin{equation}\label{bridge}
T_G(x,y)=x\sum_{A\subseteq E\setminus \{e\}}(x-1)^{c(A)-c(G)-1}(y-1)^{|A|+c(A)-|V|}=xT_{G/ \{e\}}(x,y).
\end{equation}
If $e$ is a loop of $G$, the number of $A$ only be changed by deleting $e$ from $G$, we can also obtain 
\begin{equation}\label{loop}
T_G(x,y)=T_1+T_2=T_{G\setminus e}(x,y)+(y-1)T_{G\setminus e}(x,y)=yT_{G\setminus e}(x,y).
\end{equation}
This completely prove this lemma by \ref{Tgxy}, \ref{bridge},and \ref{loop}.
\end{proof}
\noindent
\textbf{Remark.}\emph{If $e$ is the bridge of $G$, the Tutte polynomial $T_{G\setminus e}(x,y)=T_{G/ e}(x.y)$, since they have the same remain rank function in the sense of graph matroids.}
\begin{cor}\label{LGthGz}
Suppose $G$ as a finite graph and set $r=d-c(G)$, then for $e\in E(G)$
\[
L_G(t)=\begin{cases}
L_{G\setminus e}(t)+tL_{G/ e}(t) &\text{if}\quad \text{$e$ neither bridge or loop},\\
(1+t)L_{G/ e}(t),&\text{if}\quad \text{$e$ is bridge},\\
L_{G\setminus e}(t),&\text{if}\quad \text{$e$ is loop}
\end{cases}
\]
Furthermore, the corresponding $h^*$-polynomials satisfy the following recurrences
\[
h_G^*(z)=
\begin{cases}
h_{G\setminus e}^*(z)+z(1-z)\dfrac{d}{dz}h_{G/e}^*(z)+rz h_{G/e}^*(z),
&\text{if }\quad \text{$e$ neither bridge or loop},\\
(1+(r-1)z)h_{G/ e}^*(z)+z(1-z)\dfrac{d}{dz}h_{G/e}^*(z),&\text{if }\quad \text{$e$ is a bridge},\\
h_{G\setminus\{e\}}^*(z), &\text{if}\quad \text{$e$ is loop}.
\end{cases}
\]
where $r=\dim(\mathcal{Z}(G))=|V|-c(G)$.
\end{cor}
\begin{proof}
Consider $e$ is a common edge of $G$, by \ref{LZt} and the recurrence \ref{TGxy},
\begin{equation}\label{tMM}
L_G(t)=t^rM_G(1+\frac{1}{t},1)=t^r\left(M_{G\setminus e}(1+\frac{1}{t},1)+M_{G/ e}(1+\frac{1}{t},1)\right)
\end{equation}
Since $e$ have no especial property,
\[
\dim(\mathcal{Z}(G\setminus e)=|V|-c(G)=r,\quad \dim(\mathcal{Z}(G/ e))=|V|-1-c(G)=r-1.
\]
Consequently \ref{tMM} be converted to other form by \ref{LZt}
\begin{equation}\label{LGt1}
L_G(t)=L_{G\setminus e}(t)+tL_{G/ e}(t).
\end{equation}
If $e$ as a bridge of $G$, by \ref{TGxy},
\begin{equation}\label{LGt2}
L_G(t)=t^{r-1}(1+t)M_{G/ e}(1+\frac{1}{t},1)=(1+t)L_{G/ e}(t),
\end{equation}
since $M_G(1+\frac{1}{t},1)=\frac{1+t}{t}M_{G/ e}(1+\frac{1}{t},1)$.

If $e$ is self-loop of $G$, after deleting $e$ gives $M_G(1+\frac{1}{t},1)=M_{G\setminus e}(1+\frac{1}{t},1)$ by \ref{TGxy} and unchange the dimension,
\begin{equation}\label{LGt3}
L_G(t)=t^rM_{G\setminus e}(1+\frac{1}{t},1)=L_{G\setminus e}(1+\frac{1}{t},1).
\end{equation}
By \ref{LGt1},\ref{LGt2} and \ref{LGt3}, we proved the recurrence og $L_{G}(t)$. And using the definition of Ehrhart series to obtain the recurrence of $h_G^*(z)$ corresponding to $L_G(t)$.
\end{proof}
Next we can add some leaf node to $G$, considers the resulting changes in the Ehrhart polynomial and $h^*$-polynomial and defines $G+v$ denote add leaf $v$ to $G$, each connected to a previously existingvertex by exactly one new edge.
\begin{cor}\label{leaf}
For finite undirected graph $G$, let $\varGamma_k=\{v_1,v_2,\cdots,v_k\}$ is a leaf-set, then
\[
L_{G+\varGamma_k}(t)=(1+t)^kL_G(t).
\]
\end{cor}
\begin{proof}
Let we assuming $e_i$ is the edge associated with $v_i$ for $1\leq i\leq k$, and then every $e_i$ is bridge and the zonotope unchange by whether deleting or contracting the edge $e_i$. By corollary \ref{LGthGz}, we obtain the recurrence
\[
L_{G+\varGamma_k}(t)=L_{(G+\varGamma_{k-1})\setminus \{e_k\}}(t)+tL_{(G+\varGamma_{k-1})/\{e_k\}}(t)=(1+t)L_{G+\varGamma_{k-1}}(t),
\]
The theory can be proven by proceeding inductively in this manner.
\end{proof}

\section{$h^*$-polynomial of the graphical zonotope}\label{section3}
\subsection{Regular Unimodular Triangulations and the Integer Decomposition Property}
The study of the algebraic properties of polynomials is a key area of  combinatorial reseach.A polynomial $h(t)=\sum_{i=0}^dh_it^i$ of degree $d$ is called \textbf{unimodal} if its coefficient satisfying the following inequality
\[
h_0\leq h_1 \leq \cdots \leq h_k \geq \cdots \geq h_{d-1} \geq h_d
\]
for some $k\in \{0,1,\cdots,d\}$ and we say $h_k$ is \textbf{peak} at $k$ of $h(t)$. And we call the polynomial $h(t)$ is \textbf{palindromic} if its coefficient satisfying $h(t)=t^dh(\frac{1}{t})$. If it possesses both of these properties simultaneously, then the coefficient has centerly symmetric and can behavir peak at $d/2$ if $d$ is even or at $(d-1)/2$ and $(d+1)/2$ if $d$ is odd. Stanley \cite{stanley1989} has a well-known conjecture was original formulated in the language of commutative algebra and implies that the $h^*$-polynomial $h_{\mathcal{P}}^*(z)$ of any polytope $\mathcal{P}$ has unimodal coefficients if it having the \textbf{Integer Decomposition Property(IDP)} or say it is \textbf{integrally closed}. A integral polytope $\mathcal{P}$ has \textbf{IDP} if for every positive integer $k$ and every integer point $\mathbf{x}\in k\mathcal{P}$ there exist integer points $\mathbf{x}_1,\mathbf{x}_2,\cdots,\mathbf{x}_k\in \mathcal{P}$ such that $\mathbf{x}_1+\mathbf{x}_2+\cdots+\mathbf{x}_k=\mathbf{x}$. But this conjection has been proven by Ferroni \cite{ferroni2026} to not hold generally. 

By definition of graphical zonotope, every graphical zonotope are integral polytope. Every convex polytope can be trigulated using no new vertices. We call a triangulation $T$ \textbf{unimodular} if each simplex
\[
\Delta=conv\{\mathbf{v}_0,\mathbf{v}_1,\cdots,\mathbf{v}_k\}\in T
\]
is \textbf{unimodular} that the vectors $\mathbf{v}_1-\mathbf{v}_0,\mathbf{v}_2-\mathbf{v}_0,\cdots,\mathbf{v}_k-\mathbf{v}_0$ form a lattice basis of $span(\Delta)\cap \ZZ^d$. But we also can subdivide zonotope into zonotopes. A subdivision of a polytope is called regular if it is induced by projecting the lower faces of a suitable lifting of a finite point configuration. A regular subdivision whose maximal cells are simplices is called a \textbf{regular triangulation}. A \textbf{zonotope tiling} of a zonotope $\mathcal{Z}=\mathcal{Z}(X)$ is a subdivision $\mathcal{P}$ of $\mathcal{Z}$ such that the maximal cells and all faces of $\mathcal{P}$ are translates of zonotpes defined from subsets of $X$. The finest among such tilings decompose $\mathcal{Z}$ into parallelepiped, and we call them \textbf{fine or cubical zonotopal tilings} for that reason.

\begin{theo}[\cite{beck2018},\textbf{Corollary 7.5.10}]\label{tiling}
Every zonotope has a regular fine zonotopal tiling.
\end{theo}

\begin{lem}\label{unitri}
For any finite undirected graph $G$, the graphical zonotope $\mathcal{Z}_G$ admits a regular unimodular triangulation.
\end{lem}
\begin{proof}
Let $\dim(\mathcal{Z}_G)=r=d-c(G)$. If $r=0$, then $\mathcal{Z}_G$ is a lattice point, and the assertion is valid. We may therefore assume that $r\geq1$. Since loops contribute only integral translations, we may delete all loops. By the representation established in Section \ref{section2}, the graphical zonotope $\mathcal {Z}_G$ is an integral translate of $\mathcal{Z}(X_G)=\sum_{e\in E(G)}[0,u_e]$. Both regularity and unimodularity are preserved under integral translations. It therefore suffices to construct a regular unimodular triangulation of $\mathcal{Z}(X_G)$.

By Theorem \ref{tiling}, a generic lifting of the generating vectors induces a regular fine zonotopal tiling $\mathcal{S}$ of $\mathcal{Z}(X_G)$. Each maximal cell of $\mathcal{S}$ has the form
\begin{equation}\label{PiF}
Q_F=\bar{f}_F+\sum_{e\in E(G)}[0,u_e].
\end{equation}
where $\bar{f}_F\in \ZZ^d$ and $(u_e)_{e\in F}$ is abasis of the vector configuration $X_G$. By lemma \ref{zdep}, $F$ is a maximal spanning forest of $G$, and the vectors $(u_e)_{e\in F}$ form a lattice basis of
\[
\Lambda_G=\operatorname{span}_{\RR}(X_G)\bigcap \ZZ^d.
\]
Consequently, every maximal cell $Q_F$ is lattice-equivalent to the unit cube $[0,1]^r$.

Fix a total ordering of all vertices of $\mathcal{S}$. Applying successive pulling refinements \cite{haase2021} according to this ordering yields a triangulation $\mathcal{T}$ of $\mathcal{S}$. Since the same ordering is used on every cell, the induced triangulations agree on common faces. Moreover, pulling refinements preserve regularity. Hence $\mathcal{T}$ is a regular triangulation. It remains to establish unimodularity. We first observe that every pulling triangulation of the unit cube $[0,1]^r$ is unimodular. We prove this by induction on $r$. The assertion is immediate for $r=1$. Suppose that it holds in dimension $r-1$, and let $v$ be the first vertex in the pulling order. Every maximal simplex in the pulling triangulation is the convex hull of $v$ and a maximal simplex in the induced pulling triangulation of a facet not containing $v$). Each such facet is lattice-equivalent to $[0,1]^{r-1}$. By the induction hypothesis, its induced triangulation is unimodular. Furthermore, the lattice height of $v$ above each facet not containing $v$ is one. The lattice pyramid volume formula therefore implies that every resulting $r$-simplex has normalized volume one. Thus every pulling triangulation of the unit cube is unimodular. Since each maximal cell $Q_F$ is lattice-equivalent to $[0,1]^r$, the restriction of $\mathcal{T}$ to $Q_F$ is unimodular. It follows that $\mathcal{T}$ is a regular unimodular triangulation of $\mathcal{Z}(X_G)$, and hence of $\mathcal{Z}_G$.
\end{proof}

\begin{lem}\label{simIDP}
Every unimodular lattice simplex has Integer Decomposition Property.
\end{lem}
\begin{proof}
Suppose unimodular $d$-simplex
\[
\Delta:=conv\{v_0,v_1,\cdots,v_d\}
\]
For any positive integer $k$, set $x\in k\Delta \cap \ZZ^d$, then $x/k \in \Delta \cap \ZZ^d$. There existing $\lambda_i\in [0,k]$ for $i=0,\cdots,d$ such that
\begin{equation}\label{xlambda}
x=\sum_{i=0}^d\lambda_iv_i,\quad \sum_{i=0}^d\lambda_i=k.
\end{equation}
Since $\Delta$ is unimodular and $v_1-v_0,\cdots,v_d-v_0$ form a basis of sublattice,
\[
x-kv_0=\sum_{i=1}^d\lambda_i(v_i-v_0)\in span(\Delta)\cap \ZZ^d,
\]
thus $\lambda_i \in \ZZ_{\geq0}$ for $i=1,\cdots,d$. And by \ref{xlambda}
\[
\lambda_0=k-\sum_{i=1}^d\in \ZZ_{\geq0}.
\]
For the nonzero coordinates of solution vector of $\sum_{i=0}^d\lambda_i=k$ at most $k$.
Then by \ref{xlambda} and existing $k$ vertices $x_1,\cdots,x_k$ of $\Delta$ such that
\[
x=x_1+x_2+\cdots+x_k,
\]
thus it has IDP.
\end{proof}
\begin{cor}\label{IDP}
Any integral polytope that admits a unimodular triangulation has the Integer Decomposition Property.
\end{cor}
\begin{proof}
For any integral polytope $\mathcal{P}$, exist a triangulation $T$ such that $\mathcal{P}=\bigcup_{\Delta \in T}\Delta$. For any positive integer $k$ and every integer point $y\in k\mathcal{P}$, there existing a simplex satisfying $y \in k\Delta$.By lemma \ref{simIDP}, existing integer point $y_1,\cdots,y_k\in \Delta \subseteq \mathcal{P}$ such that
\[
y=y_1+y_2+\cdots+y_k.
\]
So $\mathcal{P}$ has IDP and proved this corollary.
\end{proof}
Here we cite Beck's lattice zonotope theorem to vertify the unimodality.
\begin{theo}[Beck, \cite{beck2023}]\label{beck}
Let $\phi$ be a combinatorially positive valuation and let $\mathcal{Z}$ be an $d$-dimensional lattice zonotpe. Then the $h^*$-polynomial has only real roots.
\end{theo}
Since the coefficient of $h^*$-polynomial of lattice polytope are nonnagative,  then if its all roots are real, its coefficient are log-concavity and unimodal. Next we denotes the interior(relative) of polytope $\mathcal{P}$ with symbol $\mathcal{P}^{\circ}$.
\begin{lem}\label{empty}
For a finite graph $G$ and its graphical zonotope $\mathcal{Z}_G$, then $\mathcal{Z}_G^{\circ} \cap \ZZ^r \neq \emptyset$ if and only if $G$ have no bridge.
\end{lem}
\begin{proof}
\textbf{Ehrhart-Macdonald reciprocity} gives $L_{\mathcal{P}}(-t)=(-1)^{\dim\mathcal{P}}L_{\mathcal{P}^{\circ}}(t)$ for convex rational polytope $\mathcal{P}$. And $\mathcal{Z}_G^{\circ}\cap \ZZ^r\neq \emptyset$ is equivalent to $L_{\mathcal{Z}_G^{\circ}}(1)=\#(\mathcal{Z}_G^{\circ}\cap \ZZ^r)>0$. By \ref{LGt},
\begin{equation}\label{LG1}
L_{\mathcal{Z}_G^{\circ}}(1)=(-1)^rL_{\mathcal{Z}_G}(-1)=T_G(0,1),
\end{equation}
thus we just to prove $T_G(0,1)>0$ if and only if $G$ have no bridge. Next we prove it by contradiction, suppose $e$ is the bridge of $G$, by the recurrence in \ref{TGxy},
\[
T_G(x,y)=xT_{G\setminus e}(x,y)
\]
and then $T_{G}(0,1)=0$, it contradicts our hypothesis $T_G(0,1)>0$. Therefore the necessity holds. For sufficiency, we consider $E(G)\neq \emptyset$ since $\mathcal{Z}_G=\mathbf{0}$ if $E(G)=\emptyset$. And form a induction for its vertex and edge set. If $G$ has only one vertex and some loops, by \ref{TGxy} and \ref{LG1},
\begin{equation}\label{MG01}
T_G(0,1)=1\times T_{G\setminus\{loop\}}(0,1)=1.
\end{equation}
For general case, assuming $e$ is a non-bridge edge of $G$. And by \ref{TGxy},
\[
T_G(0,1)=T_{G\setminus e}(0,1)+T_{G/ e}(0,1).
\]
We can claim that the graph $G/ e$ also have no bridge. Since if $f$ is bridge of $G/ e$, resulting in $(G/ e)\setminus f$ is unconnected after deleting $f$. Thus $(G\setminus f)/e$ is unconnected condradicts prerequisite, then $G/ e$ have no bridge. Repeat the recurrence above and gives $T_{G/ e}(0,1)>1$. While by the ralation between Ehrhart polynomial and Tutte polynomial, $T_{G\setminus e}\geq0$, by \ref{MG01}, $T_G(0,1)>0$ if $G$ have no bridge.
\end{proof}
\begin{cor}
Let $G$ be a pseudograph and $r=\dim(\mathcal{Z}_G)$, then
\[
\deg h_G^*(z)=\begin{cases}
r, &\text{if}\quad $G$ \text{is bridgeless},\\
r-1,&\text{if}\quad $G$ \text{contains a bridge}.
\end{cases}
\]
\end{cor}
\begin{proof}
Recall that the \emph{codegree} of a lattice polytope $\mathcal{P}$ is defined by
\[
codeg(\mathcal{P}):=\min\{k\geq1: k\mathcal{P}^{\circ}\cap \ZZ^d\neq \emptyset\}
\]
The graphical zonotope $\mathcal{Z}_G$ is centrally symmetric about
\[
\xi_G=\frac{1}{2}\sum_{jk\in E(G)}(\mathbf{e}_j+\mathbf{e}_k).
\]
Since $2\xi_G$ is an integer vector and $2\xi_G\in 2\mathcal{Z}_G^{\circ}$, then $codeg(\mathcal{Z}_G)\leq2$. By lemma \ref{bridge}, the codegree is one precisely when $G$ is bridgeless. Thua $codeg(\mathcal{Z}_G)$ either 1 or 2. Applying the identity
\[
codeg(\mathcal{P})+\deg h_{\mathcal{P}}^*(z)=\dim(\mathcal{P})+1
\]
to prove this lemma.
\end{proof}

\begin{lem}\label{coeff}
Suppose $\mathcal{P}$ is an integral $d$-polytope that contains an interior lattice point. Then its $h^*$-polynomial $h_{\mathcal{P}}^*(z)=h_d^*z^d+\cdots+h_1^*z+h_0^*$ satisfies
\[
h_0^*+h_1^*+\cdots+h_{j+1}^*\geq h_d^*+h_{d-1}^*+\cdots+h_{d-j}^*\quad  \text{for}\quad 0\leq j\leq [d/2]-1
\]
and
\[
h_0^*+h_1^*+\cdots+h_j^*\leq h_d^*+h_{d-1}^*+\cdots+h_{d-j}^*\quad \text{for}\quad 0\leq j\leq d.
\]
\end{lem}
\begin{proof}
Let $\mathcal{P}$ be an integral $d$-polytope that contains an interior lattice point. Then the $h^*$-polynomial has follows decomposition form
\[
h_{\mathcal{P}}^*(z)=a(z)+zb(z)
\]
where $a(z)=\sum_{i=0}^da_iz^i$ and $b(z)=\sum_{i=0}^{d-1}b_iz^i$ are palindromic and nonnegative. Comparing the coefficient besides in identity and letting $b_{-1}=0$,
\begin{equation}\label{aibi}
h_i^*=a_i+b_{i-1},\quad 0\leq i\leq d
\end{equation}
Since they are palindromic, and using \ref{aibi} to obtain
\begin{equation}\label{ident}
h_i^*-h_{d-i+1}^*=a_i-a_{i-1},\quad and \quad h_{d-i}^*-h_i^*=b_i-b_{i-1}.
\end{equation}
For the first inequality, consider the subtraction and \ref{ident}
\[
\sum_{i=0}^{j+1}h_i^*-\sum_{i=0}^jh_{d-i}^*=a_{j+1}\geq0,
\]
samely the subtraction
\[
\sum_{i=0}^jh_{d-i}^*-\sum_{i=0}^jh_i^*=b_j\geq0.
\]
Thus we have proved the two inequalities.
\end{proof}

\begin{proof}[Proof of Theorem \ref{hGz}]
For ang finite undirected graph $G$,the zonotope $\mathcal{Z}_G$ is integer polytope, while by lemma \ref{unitri} and corollary \ref{IDP}, therefore we say every graphical zonotope has IDP. While every graphical zonotope is lattice polytope and then by \ref{beck} that $h_G^*(z)$ is log-concave and unimodal. And we can completely vertify the theorem by lemma \ref{empty} and lemma \ref{coeff}.
\end{proof}

\subsection{Palindromicity and Gorenstein Grahical Zonotope}By theorem \ref{EhrGz}, the Ehrhart polynomial and the $h^*$-polynomial of $\mathcal{Z}_G$
\[
L_G(t)=\sum_{k=0}^rc_kt^k\quad and \quad h_G^*(z)=(1-z)^r+z\sum_{k=1}^rc_kA_k(z)(1-z)^{r-k}
\]
where $c_k$ denotes the number of the forest subgraph of $G$ with $k$ edges and node $[d]$. In this subsection, we study the Ehrhart polynomial and the $h^*$-polynomial is palindromic when $G$ under what condition. We call a polytope $\mathcal{P}$ that contains the origin in its interior \textbf{reflexive} if it is integral and has the hyperplane description
\[
\mathcal{P}=\{\mathbf{x}\in \RR^d : \mathbf{Ax}\leq \mathbf{1}\},
\]
where $\mathbf{A}$ is an integral matrix and $\mathbf{1}$ denotes a vector all of whose coordinates are 1.
\begin{theo}[\cite{hibi1992},\textbf{Hibi's palindromic theorem}]\label{refle}
Let $\mathcal{P}$ be a $d$-polytope, then its $h^*$-polynomial is palindromic if and only if existing positive integer $k$ and interior lattice point $p$ such that $k\mathcal{P}-p$ is reflexive polytope.
\end{theo}

Following \textbf{proposion.39(iii)} in \cite{pilaud2018}, its gives the facet of $\mathcal{Z}_G$ correspond to minimal cuts of $G$

\begin{lem}\label{facet}
Let $G=(V,E)$ be a finite connected simple graph and $B$ be a bond of $G$. Then $B$ determines a facet $F_B$ of $\mathcal{Z}_G$, which is a translate of the graphical zonotope generated by the edges in $E\setminus B$, and after translating $\mathcal{Z}_G$ to its center, the lattice distance from the origin to $F_B$ is $\frac{|B|}{2}$.
\end{lem}
\begin{proof}
We using $B$ denotes a bond of $G$ and $F_B$ denotes the facet corresponding to $B$. Define a linear projection $\phi_S(x)=\sum_{v\in S}x_v$, where $S$ is the vertex subset of $V$. Then for every $e=jk$,
\begin{equation}\label{phis}
\phi_S(u_e)=\begin{cases}
0, &\text{if}\quad e\notin B,\\
1, &\text{if}\quad j\in S , k\in V\setminus S,\\
-1,&\text{if}\quad j\in V\setminus S , k \in S.
\end{cases}
\end{equation}
Define a zonotope
\begin{equation}\label{FB}
\bar{\mathcal{Z}}_G=\sum_{e\in E(G)}[-\frac{u_e}{2},\frac{u_e}{2}]=\mathcal{Z}_G-\frac{1}{2}\sum_{e\in E(G)}u_e,
\end{equation}
then $\bar{\mathcal{Z}_G}$ is \textbf{centrally symmetric} about the origin(a polytope $\mathcal{P}$ is called centrlly symmetric if can translate polytope $\mathcal{P}$ by some vector $\mathbf{b}$ such that $\mathcal{P}+\mathbf{b}$ is symmetric about the origin.) and $\mathcal{Z}_G$ is centrally symmetric about $\xi_G=\frac{1}{2}\sum_{e\in E(G)}u_e$. Thus letting
\[
F_B=\{x\in \bar{\mathcal{Z}}_G: \phi_S(x)=\frac{|B|}{2}\}=\sum_{e\notin B}[-\frac{u_e}{2},\frac{u_e}{2}]+\sum_{e\in B}f_e.
\]
where $f_e$ is a tranlation and the last identity since \ref{phis}.Then it is a tranlate of graphical zonotope generated by the edges of $E\setminus B$ and its dimension equal to $|V|-c(G)-1$ since delete $B$ such that the number of connected components of $G$ add 1. Then it is a facet of $\mathcal{Z}_G$. And since $B\neq \emptyset$, hence existing an edge $e\in B$ such that $\phi_S(u_e)=\pm1$ by \ref{phis} and $\phi_S$ is primitive integer linear, its gives the distance from $F_B$ to the origin is $\frac{|B|}{2}$ by \ref{FB}.And we proved this lemma.
\end{proof}

\begin{lem}\label{f(t)}
Let $f(t)$ be a polynomial of degree $d$ satisfy $f(0)\neq 0$, and suppose that
\[
\sum_{t\geq0}f(t)z^t=\frac{g(z)}{(1-z)^{d+1}},
\]
it satisfying $f(-t)=(-1)^df(t-k)$ for every integer $t$ and $f(-1)=f(-2)=\cdots=f(-(k-1))=0$ for positive integer $2\leq k\leq d+1$, then $g(z)$ is a palindromic polynomial of degree at most $d+1-k$.
\end{lem}
\begin{proof}
By the polynomial generating functions
\begin{equation}\label{sum1}
\sum_{t\geq1}f(-t)z^t=\sum_{t<0}f(t)\frac{1}{z^t}=\frac{(-1)^{d}z^{d+1}g(\frac{1}{z})}{(1-z)^{d+1}},
\end{equation}
since the identity $\sum_{t\geq0}f(t)z^t+\sum_{t<0}f(t)z^t=0$.On the other hand, using the assumed functional equation
\[
\sum_{t\geq 1}f(-t)z^t=\sum_{t\geq1}(-1)^df(t-k)z^t=(-1)^dz^k\sum_{t\geq 1-k}f(t)z^t.
\]
and by assuming condition $f(-1)=\cdots=f(1-k)=0$,
\begin{equation}\label{sum2}
\sum_{t\geq1}f(-t)z^t=(-1)^dz^k\sum_{t\geq0}f(t)z^t=\frac{(-1)^dz^kg(z)}{(1-z)^{d+1}}
\end{equation}
Combinating \ref{sum1} with \ref{sum2}, gives $g(z)$ satisfying
\[
g(z)=z^{d+1-k}g(\frac{1}{z}),
\]
then it is a palindromic polynomial with degree at most $d+1-k$.
\end{proof}

\begin{lem}\label{cycle}
For graph $G$ with $d$ nodes,
\begin{enumerate}
\item If $G$ is a tree graph, then $L_G(t)=(1+t)^{d-1}$ and $h_G^*(z)=A_{d-1}(z)$ is palindromic.
\item If $G$ is a cycle graph, then $L_G(t)=(1+t)^d-t^d$ and $h_G^*(z)=A_d(z)$ is palindromic.
\end{enumerate}
\end{lem}
\begin{proof}
Assuming $G$ is tree with $d$ nodes, by corollary \ref{leaf},
\[
L_G(t)=(1+t)^{d-1},
\]
since repeatly substract leaf of $G$ and only an isolated vertex. Then the Ehrhart series
\[
Ehr_G(z)=1+\sum_{t\geq1}L_G(t)z^t=\frac{A_{d-1}(z)}{(1-z)^d},
\]
while Eulerian polynomial is palindromic and then $h_G^*(z)=A_{d-1}(z)$ is palindromic with $d-2$.
If $G$ be a cycle, by \ref{LZGt},
\[
L_G(t)=\binom{d}{d-1}t^{d-1}+\cdots+\binom{d}{1}t+1=(1+t)^d-t^d,
\]
then $L_G(t)-1$ is palindromic since $\binom{d}{d-k}=\binom{d}{k}$. And the Ehrhart series
\[
Ehr_G(z)=\frac{A_d(z)}{(1-z)^d}
\]
is a palindromic polynomial with degree $d-1$.
\end{proof}
\begin{proof}[proof of theorem \ref{h*z}] If $E(G)=\emptyset$, then $\mathcal{Z}_G=\{0\}$ and $h_G^*(z)=1$. Thus all three conditions hold. We assume that $E(G)\neq \emptyset$ after and will proves this theorem as the following step.

\textbf{(I)$\rightarrow$(II)}. Suppose $h_G^*(z)$ is palindeomic, and thus $\mathcal{Z}_G$ is Gorenstein polytope.  By lemma \ref{refle}, existing positive integer $\kappa$ and lattice point $p \in \kappa \mathcal{Z}_G$ such that $\kappa\mathcal{Z}_G-p$ is reflexive polytope.  Let $B$ denotos an arbitary bond of $G$. By \ref{facet}, existing a pair of opposite facets of $\mathcal{Z}_G$ are subjected to $B$ and its lattice width is $|B|$. Since lattice width is invariant under translations and scales linearly under positive dilations, the corresponding pair of facets of $Q$ has lattice width $\kappa|B|$. On the other hand, reflexivity implies that both facets have lattice distance one from the origin. Hence the width between them is two. Therefore,
\[
\kappa|B|=2.
\]
Since $\kappa$ is a fixed positive integer independent of $B$, either $\kappa=1$ and every bond has cardinality two, or $\kappa=2$ and every bond has cardinality one. This proves (II).

\textbf{(II)$\rightarrow$(III)}. We suppose that condition (II) hold. We may consider each connected component separately since every bond belonging to a connected component. If $|B|=1$,i.e,all $bond$ of $G$ have only an edge, then the only edge is a bridge since deleted it can result in adding connected components of $G$. Therefore all edges of $G$ are bridge and $G$ is a forest. Now suppose that $|B|=2$. Since every bridge forms a bond of cardinality 1, $G$ has no bridges. Consequently, every edge-containing block $H$ of $G$ is 2-connected. Suppose, for a contradiction, that some such block $H$ is not a cycle. Since $H$ is 2-connected, every vertex of $H$ has degree at least 2. If every vertex had degree exactly 2, then, by connectedness, $H$ would be a cycle. Therefore, there exists $v\in V(H)$ such that $\deg(v)\geq3$. We use the following property of blocks: every connected component of $G-V(H)$ is adjacent to at most one vertex of $H$, setting $C_i,\cdots,C_i$. And let $S$ consist of $v$ together with all connected components of $G\setminus V(H)$ adjacent to $v$, be writen
\[
S=\{v\}\cup \bigcup_{v\in G_i}V(C_i)
\]
By construction, $G|_S$ is connected. Furthermore, \(H-v\) is connected, and every component of $G-V(H)$ not included in $S$ is adjacent to a vertex of $H-v$. Hence $G|_{V\setminus S}$ is also connected and the edges between $S$ and $V\setminus S$ are precisely the edges of $H$ incident with $v$. Its gives
\[
W:=\{jk: j\in S, k\in V\setminus S\}
\]
as a bond of $G$, but $|W|\geq3$ since $deg(v)\geq3$ and its converse to all bonds radix equals 2. Then for all edge-containing blocks are cycle. Thus (III) holds.

\textbf{(III)$\rightarrow$(I)}. Let symbol $\bar{G}$ denotes the graph that after deleting loops from $G$. If $\bar{G}$ is a nonempty forest with $d$ nodes, then $\bar{G}$ can be written a disjoint union of trees $\bar{G}=\bigcup_{i=1}^sT_i$ which $s$ equals the number of connected exponennts. By lemma \ref{union} and \ref{cycle},
\begin{equation}\label{Ltree}
L_{\bar{G}}(t)=\prod_{i=1}^rL_{T_i}(t)=\prod_{i=1}^r(1+t)^{d_i-1}=(1+t)^r,
\end{equation}
where $d_i$ denotes the number of vertices in tree $T_i$ and the last identity derives from $r=d-s$. Then $L_{\bar{G}}(-t)=(-1)^rL_{\bar{G}}(t-2)$ and $L_{\bar{G}}(-1)=0$, by lemma \ref{f(t)}, the $h^*$-polynomial $h_{\bar{G}}^*(z)$ is palindromic. Next we consider aother case, suppose $C_1,C_2,\cdots,C_s$ are all blocks of $\bar{G}$ and $\bar{G}=\bigcup_{i=1}^sC_i$ as a disjiont union in edge-set. Then by lemma \ref{union} and \ref{cycle},
\begin{equation}\label{Lblock}
L_{\bar{G}}(t)=\prod_{i=1}^sL_{C_{i}}(t)=\prod_{i=1}^s((1+t)^{d_i}-t^{d_i}).
\end{equation}
where $d_i$ denotes the number of vertices of each block $C_i$. While
\[
L_{C_i}(-t)=(1-t)^{d_i}-(-t)^{d_i}=(-1)^{d_i-1}(t^{d_i}-(t-1)^{d_i})=(-1)^{d_i-1}L_{C_i}(t-1),
\]
then by \ref{Lblock}
\[
L_{\bar{G}}(-t)=\prod_{i=1}^sL_{C_i}(-t)=(-1)^rL_{\bar{G}}(t-1).
\]
By lemma \ref{f(t)}, $h_{\bar{G}}^*(z)$ is palindromic.
\end{proof}
\noindent \textbf{Remark.} \emph{Loops contribute only integral translations to the graphical zonotope as above and do not belong to any bond. Consequently, deleting loops preserves both the $h^*$-polynomial and the bond structure of the graph. But parallel edges affect both lattice-point enumeration and bond cardinalities.}

Besides the various polynomial algebraic properties discussed above, and we say polynomial $h(t)$ has $\gamma$-positivity, if $h(t)$ can be written as
\begin{equation}\label{gammapositive}
h(t)=\sum_{k=0}^{[d/2]}\gamma_kt^k(1+t)^{d-2k}
\end{equation}
and $\gamma_k\geq0$ for any $0\leq k\leq[d/2]$. As we all know, any palindromic polynomial $h(t) \in \RR[t]$ satisfy all coefficients are nonnagative and all roots are real with constant is 1 if and only if $h(t)$ is $\gamma$-positive. Then $h_G^*(z)$ is $\gamma$-positive under theorem \ref{h*z}.

\section{Applications to special families of graphs}\label{section4}
In this section, we apply the results established in the preceding sections to several famillies of graphs, including complete bipartite graph, wheel graph, and cactus graph. We calculates their Ehrhart polynomial and $h^*$-polynomial of its graphical zonotope by computer software to vertify our studies. Moreover, we also provide some open problems about this zonotope to be extended furtherly. And for computational purposes, recall Ehrhart series rational form and gives the coefficient of $h^*$-polynomial
\[
h_j^*=\sum_{i=0}^j(-1)^i\binom{r+1}{i}L_G(j-i), \quad 0\leq j\leq r.
\]
Suppose $T_d$ is a tree or forest with $d\geq2$ nodes and $s\geq0$ edges, and $C_d$ be a cycle, by lemma \ref{cycle}, their Ehrhart polynomial and $h^*$-polynomials closedly related to Eulerain polynomial, and its coefficients is palindromic, unimodal, log-caoncave, real-rooted, and $\gamma$-positive.

Let $K_{m,n}$ be complete bipartite graph with vertices $\{v_1,\cdots,v_m,v_{m+1},\cdots,v_{m+n}\}$ for $1\leq m\leq n$. Thus its graphical zonotope which $(m+n-1)-dimension$ is given by
\[
\mathcal{Z}_{K_{m,n}}=\sum_{i=1}^m\sum_{j=m+1}^{m+n}[\mathbf{e}_i,\mathbf{e}_k] \subseteq \RR^{m+n}.
\]
Consider this cases that $m=1$ or $m=n=2$, the graph is a tree or cycle separately, then its possessing all elegent properties by lemma \ref{cycle}. 
\begin{figure}[htbp]
    \centering
    \begin{minipage}{0.3\textwidth}
        \centering
        \includegraphics[width=\linewidth]{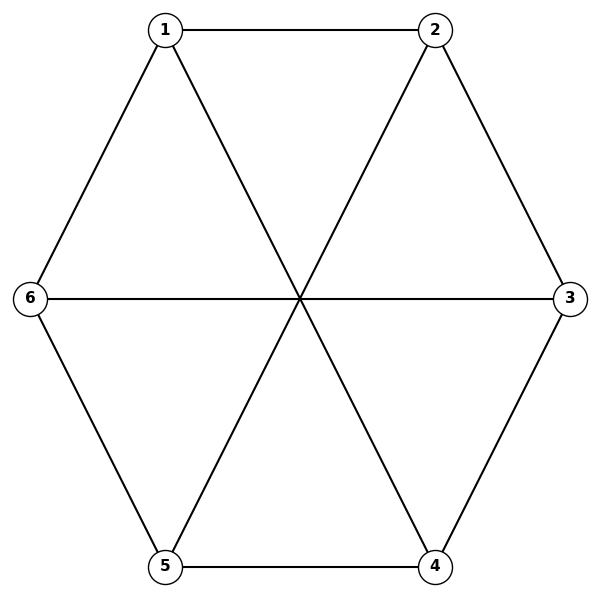}
        \caption{$K_{3,3}$}
        \label{K33}
    \end{minipage}
    \hspace{1.5cm} 
    \begin{minipage}{0.3\textwidth}
        \centering
        \includegraphics[width=\linewidth]{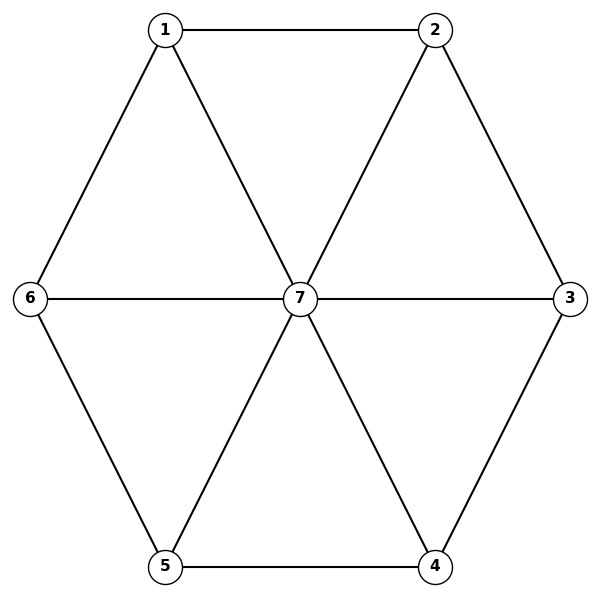}
        \caption{$W_7$}
        \label{W7}
    \end{minipage}
\end{figure}
While if $2\leq m<n$, the graph $K_{m,n}$ is 2-connected, since deleting any single vertex leaves a connected complete bipartite graph. Thus $K_{m,n}$ consists of a single block. Moreover, $K_{m,n}$ contains a cycle and has a vertex of degree at least three. Consequently, it is neither a forest nor a cycle. Theorem \ref{h*z} therefore implies that $h_{K_{m,n}}^*(z)$ is not palindromic. Small case for sepecial graph $K_{3,3}$(Figure. \ref{K33}), by \ref{LZGt} or \ref{LGt}, we computing its Ehrhart polynomial
\[
L_{K_{3,3}}(t)=81t^5+117t^4+84t^3+36t^2+9t+1
\]
and $h^*$-polynomial
\[
h_{K_{3,3}}^*(z)=20z^5+1145z^4+4886z^3+3346z^2+322z+1.
\]
Clearly, it is indeed asymmetric as we said.

And $W_d$ defined a central vertex $v_1$ connecting all vertices of $(d-1)$-cycle $\{v_2,\cdots,v_d\}$ for $d\geq4$, its corresponding to $(d-1)$-dimensional graphical zonotope is this forms
\[
\mathcal{Z}_{W_d}=\sum_{i=2}^d[\mathbf{e}_1,\mathbf{e}_i]+\sum_{i=2}^d[\mathbf{e}_i,\mathbf{e}_{i+1}],
\]
where $\mathbf{e}_j \in \RR^d$ and $\mathbf{e}_{d+1}=\mathbf{e}_2$, a small case wheel graph $W_7$(Figure. \ref{W7} and it $h^*$-polynomial as table \ref{wheel}.
\begin{table}[htbp]
  \centering
  \begin{tabular}{llll}
    \toprule
    $d$ & $h_{W_d}^*(z)$\\
    \midrule
    4 & $6z^3+15z^2+34z+1$\\
    5 & $14z^4+331z^3+605z^2+129z+1$ \\
    6 & $30z^5+1731z^4+7346z^3+4956z^2+456z+1$ \\
7 & $62z^6+8447z^5+72669z^4+112170z^3+35476z^2+1575z+1$ \\
8 & $126z^7+39831z^6+639290z^5+1913003z^4+1404530z^3+236461z^2+5398z+1$ \\
$\vdots$ & $\vdots \qquad \vdots \qquad \vdots \qquad \vdots \qquad \vdots \qquad \vdots \qquad \vdots \qquad \vdots \qquad \vdots \qquad \vdots \qquad \vdots \qquad \vdots \qquad \vdots \qquad \vdots \qquad \vdots$ \\
    \bottomrule
  \end{tabular}
  \caption{$h^*$-polynomial of wheel-zonotope}
  \label{wheel}
\end{table}

\noindent \textbf{Remark.}\emph{We performed the calculation with Sagemath and concluded that the $h^*$-polynomial of graphical zonotope of  wheel graph $W_d$ for $d\geq4$ are asymmetric, as theorem \ref{h*z} states, the two family graph no satisfying the condition (II) or (III), but it is real-rooted, log-concav, and unimodal. And it first coefficient is $[z^{d-1}]h_{W_d}^d(z)=2^{d-1}-2$.}

\begin{figure}[htbp]
\centering
\includegraphics[width=0.2\textwidth]{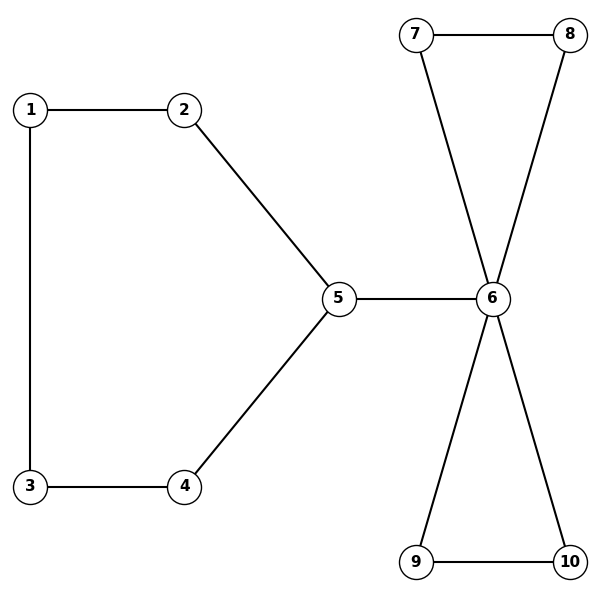} 
\caption{cactus graph $H_{10}$}
\label{cactus}
\end{figure}

A cactus graph $H_d$ is a connected graphcial which every edge is part of at most one cycle, and every block is either a cycle or a single edge. The block decomposition of graphical zonotope as lemma \ref{empty} gives explicite formulas for Ehrhart polynomial and especial coefficients of $h^*$-polynomial of this graph.
\begin{cor}
Suppose $G$ as above descripting with $\alpha$ bridges and $\beta$ cycles of lengths $r_1,\cdots,r_{\beta}$. And set the number of edges $r=\alpha+\sum_{i=1}^{\beta}(r_i-1)$. Then the Ehrhart polynomial of $\mathcal{Z}_G$ is
\[
L_G(t)=(1+t)^{\alpha}\prod_{i=1}^{\beta}\left((1+t)^{r_i}-t^{r_i}\right)
\]
and the volume $vol(\mathcal{Z}_G)=\prod_{i=1}^{\beta}r_i$.  Thus $h_1^*=2^{\alpha}\prod_{i=1}^{\beta}(2^{r_i}-1)-r-1$ since identity $h_1^*=L_G(1)-r-1$.
\end{cor}
We provides a special case such as $H_{10}$(Fig. \ref{cactus}), The graphical zonotope of $H_{10}$ can be written
\begin{align*}
\mathcal{Z}_{H_{10}}=&[\mathbf{e}_1,\mathbf{e}_2]+[\mathbf{e}_1,\mathbf{e}_3]+[\mathbf{e}_2,\mathbf{e}_5]+[\mathbf{e}_3,\mathbf{e}_4]+[\mathbf{e}_4,\mathbf{e}_5]+[\mathbf{e}_5,\mathbf{e}_6]\\&+[\mathbf{e}_6,\mathbf{e}_7]+[\mathbf{e}_6,\mathbf{e}_8]+[\mathbf{e}_7,\mathbf{e}_8]+[\mathbf{e}_6,\mathbf{e}_9]+[\mathbf{e}_6,\mathbf{e}_{10}]+[\mathbf{e}_9,\mathbf{e}_{10}],
\end{align*}

\noindent and the corresponding Ehrhart polynomial and $h^*$-polynomial are
\begin{align*}
L_{H_{10}}(t)=&45t^9+225t^8+525t^7+750t^6+719t^5+477t^4+218t^3+66t^2+12t+1.\\
h_{H_{10}}^*(z)=&1519z^8+137152z^7+1752502z^6+5868724z^5+6240280z^4
\\&+2128216z^3+198178z^2+3028z+1.
\end{align*}
Letting $e=(5,6)\in {H_{10}}$ and $\bar{H}_{10}:=H_{10}\setminus \{e\}$, and the Ehrhart polynomial and $h^*$-polynomial of the graphical zonotope of $\bar{H}_{10}$ by corollary \ref{LGthGz},
\begin{gather*}
L_{\bar{H}_{10}}(t)=45t^8+180t^7+345t^6+405t^5+314t^4+163t^3+55t^2+11t+1,\\
h_{\bar{H}_{10}}^*(z)=z^8+1510z^7+62536z^6+438250z^5+809806z^4+438250z^3+62536z^2+1510z+1
\end{gather*}
Since deleted the edge $e$, all blocks of $H_{10}$ can be divided into $C_5$ and $C_3$, by theorem \ref{h*z}, its $h^*$-polynomial is palindromic. These results purely consist of symbolic computation and can be implemented in computer algebra software such as Maple or Sagemath. And we provide some open problems and futher study:

\begin{enumerate}[label=\textbf{Problem \arabic*.}, leftmargin=*, align=left, itemsep=1em]
\item \textbf{Another graphic description of $h^*$-polynomial of graphical zonotope.} In the process of proving theorem \ref{EhrGz}, we obtain the coefficient of the Ehrhart polynomial of graphical zonotope closedly related to forest subgraph of graph. Beck \cite{beck2019} gives a closed formula for the $h^*$-polynomial of a lattice zonotope in theorem 1.4, thus can we find another graph statistics $stat(G)$ such that the $h^*$-polynomial can be written
\[
h_G^*(z)=\sum_{\mathcal{S}\in stat(G)}z^{|\mathcal{S}|}.
\]
\item \textbf{The enumeration of integral decomposition.} Theorem \ref{hGz} tell us that all graphical zonotope have IDP, namely existing positive integer $k$ and integer point $\mathbf{x}_i,\cdots,\mathbf{x}_k$ such that any integer point $\mathbf{x}$ in $k$-dilates satisfy
\[
\mathbf{x}=\mathbf{x}_i+\cdots+\mathbf{x}_k,
\]
how can the number of solutions in this set of vector equations be calculated?
\item \textbf{The relationship between $h_G^*(z)$ and Tutte polynomial.} We have derived the raltionship between the Ehrhart polynomial $L_G(t)$ and arithmetic Tutte polynomial as \ref{LGt}
\[
L_G(t)=t^rT_G(1+\frac{1}{t},1),
\]
where $r=|V(G)|-c(G)$. According to the definition of Ehrhart series to establish a identity between $h^*$-polynomial and Tutte polynomial or arithmetic Tutte polynomial.
\item \textbf{Upper and lower bounds of the root of $h^*$-polynomial.}  All lattice zonotopes are real-rooted, can we seek the bounds for the roots of the $h^*$-polynomial of graphical zonotope, or determine the roots of the polynomial associated with the zonotope corresponding to a particular family of graph?
\end{enumerate}

\subsection*{Ackonwledgement}
The author would like to thank the anonymous referees for valuable
suggestions and insightful questions to improve the presentation. And we declare that we only use artificial intelligence, include \emph{ChatGPT and Claude}, for literature search and language polishing. This research received no financial support.

\bibliographystyle{plain}
\bibliography{zonotope}
\end{document}